\documentclass[11pt,reqno,oneside]{amsart}
\usepackage[T1]{fontenc}
\usepackage{lmodern}
\usepackage{amsmath,amssymb,amsthm,mathtools}
\usepackage[letterpaper,textwidth=6.18in,textheight=8.87in,headheight=14pt,headsep=19pt,footskip=27pt]{geometry}
\makeatletter
\renewcommand{\section}{\@startsection{section}{1}%
  \z@{1.2\linespacing\@plus\linespacing}{.5\linespacing}%
  {\normalfont\scshape\centering}}
\renewcommand{\l@section}{\@tocline{1}{1.5pt}{1pc}{}{}}
\makeatother
\usepackage{microtype}
\usepackage{xcolor}
\definecolor{inklink}{RGB}{25,65,105}
\usepackage[colorlinks,allcolors=inklink,bookmarksnumbered=true]{hyperref}
\hypersetup{pdftitle={Real projective space is determined by the spectrum on forms of any one degree},pdfauthor={Kefeng Liu, Hao Xu, Yanhui Zhi}}
\allowdisplaybreaks[2]
\newtheorem{theorem}{Theorem}[section]
\newtheorem{lemma}[theorem]{Lemma}
\newtheorem{proposition}[theorem]{Proposition}

\theoremstyle{remark}
\newtheorem{remark}[theorem]{Remark}
\numberwithin{equation}{section}
\DeclareMathOperator{\Spec}{Spec}
\DeclareMathOperator{\Vol}{Vol}
\DeclareMathOperator{\Fix}{Fix}
\DeclareMathOperator{\tr}{tr}
\DeclareMathOperator{\Tr}{Tr}
\DeclareMathOperator{\Ric}{Ric}
\DeclareMathOperator{\Rm}{Rm}
\DeclareMathOperator{\Spin}{Spin}
\DeclareMathOperator{\im}{im}
\DeclareMathOperator{\Id}{Id}
\newcommand{\R}{\mathbb R}
\newcommand{\Z}{\mathbb Z}
\newcommand{\C}{\mathbb C}
\newcommand{\F}{\mathbb F}
\newcommand{\CP}{\mathbb{CP}}
\newcommand{\dd}{\mathrm{d}}
\newcommand{\ii}{\mathrm{i}}
\newcommand{\sphere}{\mathbb S}
\DeclareMathOperator{\supp}{supp}
\newcommand{\doi}[1]{\href{https://doi.org/#1}{\texttt{doi:#1}}}
\newcommand{\arxiv}[1]{\href{https://arxiv.org/abs/#1}{\texttt{arXiv:#1}}}
\newcommand{\cvgmt}[1]{\href{https://cvgmt.sns.it/paper/#1/}{CVGMT #1}}

\title[The form spectrum of real projective space]{Real projective space is determined by the\\
spectrum on forms of any one degree}
\author{Kefeng Liu}
\author{Hao Xu}
\author{Yanhui Zhi}
\address{Chongqing University of Technology}
\email[Kefeng Liu]{kefengliu@cqut.edu.cn}
\email[Hao Xu]{haoxu@cqut.edu.cn}
\email[Yanhui Zhi]{zhiyh@cqut.edu.cn}
\date{Research draft, December 15, 2026}

\begin{document}
\begin{abstract}
For each fixed $0\le p\le n$, we prove that the ordinary Hodge spectrum on
$p$-forms determines the round real projective space $\mathbb{RP}^{n}$ among closed
connected Riemannian manifolds. The competitor may be nonorientable.
This paper continues the first two authors' work on the spectral
rigidity of $\mathbb{CP}^{n}$. A key difficulty in treating
$\mathbb{RP}^{n}$ is that the identities relating curvature integrals
to Chern classes on K\"ahler manifolds are unavailable in the general
Riemannian setting.
\end{abstract}
\maketitle

\tableofcontents

\section{Introduction}\label{sec:intro}

Let $Y$ be a closed Riemannian manifold. We use the nonnegative Laplacian
$\Delta_{p,Y}=\dd\delta+\delta\dd$ on ordinary complexified $p$-forms,
where $\delta$ is the adjoint of $\dd$ for the Riemannian density.
Write $\Spec^p(Y)$ for its multiset of eigenvalues, with zero included
when present. Let $\mathbb{RP}^{n}$ carry the quotient metric of the unit
round sphere $\sphere^n$ under the antipodal map. All its unit-speed
geodesics have least period $\pi$.

\begin{theorem}\label{thm:main}
Fix integers $(p,n)$ with $n\ge1$ and $0\le p\le n$. If a closed connected
Riemannian manifold $(M,g)$ satisfies
\[
                   \Spec^p(M,g)=\Spec^p(\mathbb{RP}^{n}),
\]
then $(M,g)$ is isometric to $\mathbb{RP}^{n}$.
\end{theorem}

The theorem concerns a single prescribed degree. The dimension of $M$ is
determined by the hypothesis. The same assertion holds for every radius
$r>0$, since multiplication of a metric by $r^2$ multiplies the eigenvalues
by $r^{-2}$. We keep the ordinary and orientation-twisted form bundles
distinct. In even dimension $\mathbb{RP}^{n}$ is nonorientable and Hodge duality on
$\mathbb{RP}^{n}$ itself does not in general identify the ordinary degrees $p$ and $n-p$.

\subsection{Historical background}

\subsubsection*{Heat invariants and space forms}
Weyl's law determines dimension and volume. The heat expansion of
Minakshisundaram and Pleijel (1949) \cite{MP} and its extension to forms led to
a more geometric question. Can one recognize a constant-curvature metric
from integral curvature identities? In 1967 McKean and Singer \cite{McKS}
asked whether vanishing of all higher scalar heat coefficients forces
flatness. This is one source of the broader problem of recognizing
curvature from spectral data. In 1970 Patodi \cite[Proposition 4.1]{Patodi}
showed, in particular, how the spectra of functions and one-forms together
detect constant sectional curvature. With only one spectrum the coefficients
of the curvature integrals depend on the degree. For example, the coefficient
of the integrated scalar curvature in the first correction to the heat
trace is
\[
                \frac16\binom np-\binom{n-2}{p-1}
\]
for $n\ge2$, with an out-of-range binomial coefficient interpreted as zero.
It can vanish. The coefficient of the squared trace-free Ricci tensor in
the next heat term need not have the sign required by a positivity argument
either.

For compact orientable manifolds, Tanno \cite[Theorem A]{Tanno73}
proved in 1973 that the scalar spectrum detects constant sectional
curvature in dimensions two through five and constant positive sectional
curvature in dimension six. Ikeda \cite[p.~75]{Ikeda} records the scalar
recognition of real projective space through dimension six. The local
heat identities also apply to nonorientable manifolds. Passing to the
orientation double cover doubles both the curvature integrals and the
volume, so their ratios are unchanged. This argument requires no
isospectrality of the covers. In 1974 Tanno
\cite{Tanno74} proved one-form recognition of the round sphere for
orientable competitors in dimensions $2,3$ and $16$ through $93$.
Tsagas \cite{Tsagas} treated, among other cases, degree $\lfloor n/3\rfloor$
on round spheres in dimensions $n\ge6$ with orientable competitors.
Sections~\ref{sec:low} and \ref{sec:finish} below
separate the local curvature calculation from the global space-form
identification.

There is another version of the problem in which the competitor is
already known to be a spherical space form. In 1980 Ikeda
\cite[Theorem III]{Ikeda} proved scalar recognition of homogeneous
spherical space forms within this class. For $\mathbb{RP}^{n}$ of known curvature
one, volume alone gives a deck group of order two. The difficult step
in Theorem~\ref{thm:main} is to obtain roundness without assuming the
competitor locally symmetric. The explicit spectra of forms on spheres,
computed by Ikeda and Taniguchi \cite[Theorem 4.2]{IT}, will supply
only a high-frequency spacing property in our proof.

\subsubsection*{Periodic geodesics and the inverse problem}
The Poisson relation and the clean trace formula of Duistermaat and
Guillemin (1975) \cite{DG} relate spectral oscillations to fixed sets of the
geodesic flow. Colin de Verdi\`ere \cite{CdV} studied periodic
bicharacteristics and spectral clusters, and Kuwabara \cite{Kuwabara}
treated Laplacians on vector bundles over manifolds with common
geodesic period. The bundle evolution retains parallel transport along
the geodesics. This last factor is essential here. For $n\ge2$,
Zelditch \cite[Theorem F(b)]{Zelditch} proved in 1996 that a metric
on $\mathbb{RP}^{n}$ is round if its scalar multiplicity sequence,
volume and least common geodesic-flow period agree with the round values.
In the present problem even the underlying smooth manifold is unknown.

The geometry of metrics all of whose geodesics are closed developed in
parallel. We call such a metric a \emph{Besse metric} \cite{Besse}.
Wadsley's theorem \cite{Wadsley} gives a common period, which a priori
can be a multiple of the least period of an individual geodesic.
The Bott--Samelson--McCleary theorem severely restricts the cohomology
of the universal cover \cite[Theorem 1.1]{ALR}.
Weinstein \cite{Weinstein} related the volume of a metric with equal
prime periods to a characteristic number of the space of geodesics.
Radeschi and Wilking \cite[Theorem A]{RW} established equality of prime
periods on topological spheres of dimension at least four. Lin and
Schmidt \cite[Theorem 2]{LS}, following the projective-plane result
of Pries \cite{Pries}, obtained the rigidity theorem for Besse
manifolds covered in even degree by a homotopy sphere that we use at the
end. These results give a reason to seek the covering degree directly
from the spectrum.

\subsubsection*{The exceptional middle degree}
In 2003 Gordon and Rossetti \cite[Theorem 1.3]{GR} showed that a free
orientation-reversing isometric involution of an oriented $2m$-manifold
halves each middle-degree multiplicity on passage to the quotient.
They also explained why certain lengths disappear from the middle-degree
trace. Their Example~2.2 gives the same $m$-spectrum for the round
hemisphere with absolute boundary conditions and $\mathbb{RP}^{2m}$. Thus the
closed-manifold hypothesis is material. Their Example~2.4 exhibits the
loss of length information even among closed manifolds. On $\mathbb{RP}^{2m}$ the
specific obstruction is the identity
\[
             \tr\Lambda^m(1\oplus(-I_{2m-1}))=0.
\]
One cannot infer the period $\pi$ by retaining just the leading trace
coefficient on the model. We use the multiplicity identity on the
cover and prove a separate noncancellation result there.

\subsubsection*{Recent projective rigidity results}
For comparison, consider the problem of determining $\CP^m$ with its
Fubini--Study metric among compact K\"ahler manifolds of complex
dimension $m$ from a single $p$-form spectrum.
Li \cite[Theorem~1.2]{Li} proved rigidity for even degrees
$2\le p\le 2m-2$ satisfying $p^2-2mp+m(2m-1)/3\ne0$.
Huang--Liu--Xu--Zhi \cite[Theorem~2.10 and Example~2.13]{HLXZ}
used the first three heat coefficients to obtain two explicit ranges
of complex dimensions for each fixed $p\ge3$, including
$4\le m\le6$ and $10\le m\le136$ for $p=3$.
Liu--Xu \cite[Theorem~1]{LX} proved that the spectrum in any one
fixed degree $0\le p\le m$ determines $\CP^m$ up to holomorphic
isometry in every complex dimension. For closed connected oriented
gradient shrinking Ricci solitons, Li--Sun--Zhu \cite[Theorem~2.2]{LSZ}
showed that the first three heat coefficients detect constant sectional
curvature in a range of degrees that includes functions in every dimension.

Nifa's quantitative rigidity theorem for spherical space forms of even
order \cite[Theorem~2.2]{NS} implies, in particular, scalar spectral
rigidity of round $\mathbb{RP}^{n}$ for every odd $n\ge5$. Indeed,
$\mathbb{RP}^{n}=\sphere^n/\{\pm I\}$ is homogeneous, and exact
isospectrality gives zero matching error. Nifa also proved rigidity of
$\mathbb{RP}^{n}$ in degrees $1$ and $n-1$ in every dimension
\cite[Theorem~A]{NF} and in further ranges of degrees under weaker
spectral comparisons \cite[Theorems~C and~6.1]{NF}.

\subsection{Outline of the proof}
The model has two relevant times. After time $\pi$ a unit-speed
geodesic on $\mathbb{RP}^{n}$ returns to its initial point and
velocity, while its lift to $\sphere^n$ reaches the antipodal point.
After time $2\pi$ the lift also returns. The spectrum reveals the
second return more readily than the first. The main question is how
to recover the role of the antipodal map from a single form spectrum.

Section~\ref{sec:low} recovers the dimension and the volume
$\Vol(M)=\Vol(\sphere^n)/2$ from the leading heat coefficient. Length
settles dimension one, and the next two heat coefficients force
curvature one in dimensions two and three. For $n\ge4$ our aim is to
show that all geodesics of $M$ are closed and that its universal
Riemannian cover $X$ is a homotopy sphere of even covering degree
$q=[X:M]$. These are the hypotheses of the rigidity theorem of Lin
and Schmidt \cite{LS}.

\subsubsection*{Recovering a common period}
Every eigenform on $\mathbb{RP}^{n}$ lifts to the sphere. Along each
spherical eigenvalue family the square roots have the form
$j+(n-1)/2+O(j^{-1})$ with $j$ integral. Thus the eigenvalues of the
half-wave operator $e^{-2\pi\ii\sqrt{\Delta_{p,M}}}$ tend to the
same sign $(-1)^{n-1}$ at high frequency. The half-wave operator thus
differs from $(-1)^{n-1}\Id$ by a compact operator. Conjugation by it
preserves the principal symbol of every order-zero pseudodifferential operator.
Egorov's theorem identifies the motion of scalar symbols with the
geodesic flow $G_M^t$ on the unit tangent bundle $SM$. Since these
symbols separate points, $G_M^{2\pi}=\Id$. Section~\ref{sec:common}
then shows that $X$ is compact and describes its possible cohomology
rings. In odd dimension $X$ is already a homotopy sphere. In even
dimension the Lefschetz fixed point theorem gives $q\le2$, and any
nontrivial deck transformation reverses orientation.

\subsubsection*{What the trace detects at time $\pi$}
Section~\ref{sec:trace} localizes a Schr\"odinger trace to geodesics
of speed near one. The largest components of the fixed set of
$G_M^\pi$ give the leading terms. Each carries a phase determined by
the periodic Morse index and a weight given by the trace of parallel
transport on $p$-forms. On the model, parallel transport fixes the
velocity and negates every normal vector. Separating forms according
to whether they contain the covector dual to the velocity gives
\[
 \tr\Lambda^p(1\oplus(-I_{n-1}))
    =(-1)^p\left(\binom{n-1}{p}-\binom{n-1}{p-1}\right)
    =(-1)^p\binom np\frac{n-2p}{n}.
\]
For $2p\ne n$ this is nonzero. A proper fixed set of the involution
$G_M^\pi$ would have smaller dimension than $SM$ and hence give a
trace of lower order. Equality of spectra forces $G_M^\pi=\Id$.

\subsubsection*{The covering degree away from the middle}
The argument in Section~\ref{sec:other} now depends on the parity of $n$.
For even $n$, comparison of the trace phases shows that the
length-$\pi$ loops reverse orientation. The lifted time-$\pi$ flow
is therefore the differential of a nontrivial deck transformation
$A$, and $q=2$. Since the flow joins this differential to the identity,
the Gysin sequence forces $A^*$ to fix all cohomology below the top
degree. If the cohomology ring of $X$ had a generator below the top
degree, its top power would also be fixed, contradicting orientation
reversal. Thus $X$ is a homotopy sphere.

For odd $n$, Radeschi and Wilking give a common prime period $L$ on
$X$. The time-$\pi$ flow on $X$ is induced by a deck transformation.
Reversing the velocity shows that this transformation equals its
inverse. Thus every lifted geodesic closes after $2\pi$, and $2\pi=kL$
for some integer $k$. On the space of oriented geodesics
of $X$, Weinstein's volume formula identifies $qk^n$ with an Euler
number up to sign. Lemma~\ref{lem:odd} computes this number modulo
four by studying the immersion of the sphere of directions at a point
into the geodesic space. After a self-transverse perturbation respecting
reversal, the double points occur in pairs. The self-intersection
formula then gives $qk^n\equiv2\pmod4$. In particular $q$ is even.

\subsubsection*{Why the middle degree requires the cover}
For $n=2p$ the two binomial coefficients above cancel. We instead ask
whether a geodesic on $X$ can close at time $\pi$. Hodge star exchanges
the invariant and anti-invariant middle forms on an orientation double
cover. Applying this to $\sphere^n\to\mathbb{RP}^{n}$ and, when $q=2$,
to $X\to M$ shows that each middle-degree multiplicity on $X$ is $q/2$
times the corresponding multiplicity on $\sphere^n$. The localized
trace on $X$ must therefore decay faster than every power of the
semiclassical parameter at $\pi$, since the sphere has no such return.

Section~\ref{sec:middle} rules out cancellation among hypothetical
fixed components in two steps. The index formula for a doubled
geodesic gives the same phase on all components of maximal dimension.
The vanishing middle Betti number and the cohomology ring of $X$
imply that $X$ is spin (Lemma~\ref{lem:spin}). The lifted spectrum
also forces trivial tangent parallel transport at $2\pi$.
The corresponding spin transport is
a single sign, constant on $SX$. At any time-$\pi$ fixed vector this
sign is the square of the spin lift of the half-period transport.
Lemma~\ref{lem:sign} identifies it with the sign of the nonzero
middle exterior trace. All leading contributions would thus add,
contradicting rapid decay. Hence $\Fix(G_X^\pi)=\varnothing$.

\subsubsection*{Identifying the deck involution}
In Section~\ref{sec:degree} let $L$ be the least common period on $X$
and write $2\pi=kL$. The absence of time-$\pi$ fixed vectors makes
$k$ odd and excludes even-order stabilizers of the geodesic circle
action. Choosing an odd common multiple $\ell$ of the stabilizer
orders, we construct an equivariant map
$\Psi:SX\to\sphere^{2n-1}$. Integrating the pullback of the standard
contact volume form gives $\deg\Psi=q(k\ell)^n$.
Reversal pairs the preimages of a real regular value with equal local
signs, forcing $q=2$. Unless the deck involution acts on $SX$ by the
half-period flow, a second symmetry groups these preimages into
quadruples of equal sign. This contradicts
$\deg\Psi\equiv2\pmod4$. The same Gysin argument as above now shows
that $X$ is a homotopy sphere.

\subsubsection*{Recovering the metric}
Section~\ref{sec:finish} applies Lin--Schmidt to obtain constant
curvature. The compact simply connected cover is a round sphere of
radius $r$. Its prime period $2\pi r$ divides $2\pi$, so $r\le1$.
Volume gives $q=2r^n$. Since $q$ is positive and even, $q=2$ and
$r=1$. The deck involution must be antipodal, so the quotient is
isometric to $\mathbb{RP}^{n}$.

\medskip

\noindent{\bf Disclosure of AI assistance.}
GPT was used as an assistive tool for literature search
and proof development.
The authors take full responsibility for all content of this paper.

\section{Heat data and dimensions at most three}\label{sec:low}

Write $V_j=\Vol(\sphere^j)$ for the volume of the unit $j$-sphere.
For a closed $d$-manifold $Y$ the heat trace has the expansion
\begin{equation}\label{eq:heat}
 \Tr e^{-t\Delta_{p,Y}}\sim (4\pi t)^{-d/2}
       \sum_{j\ge0}a_{j,p}(Y)t^j,\qquad
 a_{0,p}(Y)=\binom dp\Vol(Y).
\end{equation}
The spectrum in Theorem~\ref{thm:main} is infinite, so that $p\le\dim M$.
Comparing the exponent and the leading coefficient gives
\begin{equation}\label{eq:vol}
                  \dim M=n,\qquad \Vol(M)=V_n/2 .
\end{equation}
For $n=1$, the length determines the circle, which proves the theorem.

We give the remaining low-dimensional calculations to fix all curvature
normalizations. We use full tensor norms in a real orthonormal frame,
write $s$ for scalar curvature, and take the convention in which the
unit sphere has $s=n(n-1)$. For $p=0,1$ the integrated heat formulas
\cite{Patodi,Gilkey} read
\begin{align*}
 a_{1,0}&=\tfrac16\int_Ys\,\dd V,
 &a_{1,1}&=(\tfrac d6-1)\int_Ys\,\dd V,\\
 360a_{2,0}&=\int_Y(2|\Rm|^2-2|\Ric|^2+5s^2)\,\dd V .
\end{align*}
For one-forms the second correction is
\begin{equation}\label{eq:oneheat}
 360a_{2,1}=\int_Y\big((2d-30)|\Rm|^2+
             (180-2d)|\Ric|^2+(5d-60)s^2\big)\,\dd V .
\end{equation}
Indeed, in the convention $D=\nabla^*\nabla-E$, the additional terms
beyond rank times the scalar expression are
$\tr(60sE+180E^2+30\sum_{i,j}\Omega_{ij}\Omega_{ij})$, where
$\Omega$ is the connection curvature. For the Hodge Laplacian on
one-forms $E=-\Ric$ and $\sum_{i,j}\tr(\Omega_{ij}^2)=-|\Rm|^2$.
Total divergences integrate to zero. In complementary degrees these
local coefficients agree by Hodge star on oriented coordinate charts.
This argument concerns only local coefficients and requires no global
orientation.

For $d=2$ one has $s=2K$, $|\Ric|^2=2K^2$ and $|\Rm|^2=4K^2$,
where $K$ is Gaussian curvature. Thus
\[
 a_{2,0}=a_{2,2}=\tfrac1{15}\int_Y K^2\,\dd V,
 \qquad a_{2,1}=\tfrac2{15}\int_Y K^2\,\dd V .
\]
In all three degrees $a_{1,p}$ determines $\int K$. The equalities with
$\mathbb{RP}^{2}$ give $\int_M(K-1)^2\,\dd V=0$, so $K=1$ everywhere.

For $d=3$ use $|\Rm|^2=4|\Ric|^2-s^2$ and
$|\Ric|^2=|\Ric^\circ|^2+s^2/3$, with $\Ric^\circ=\Ric-(s/3)g$.
Substitution gives
\[
 360a_{2,p}=\int_Y(5s^2+C_p|\Ric^\circ|^2)\,\dd V,
 \qquad C_0=C_3=6,\quad C_1=C_2=78.
\]
The multipliers of $\int s$ in $a_{1,p}$ are $1/6$ in degrees zero
and three and $-1/2$ in degrees one and two. Hence
$\int_Ms\,\dd V=6\Vol(M)$, and the second correction yields
\[
  5\int_M(s-6)^2\,\dd V+C_p\int_M|\Ric^\circ|^2\,\dd V=0.
\]
Both terms vanish. The curvature tensor in dimension three is determined
by the Ricci tensor, so the sectional curvature is one. In dimensions
two and three the last step is the elementary quotient argument in
Section~\ref{sec:finish}.

\section{The common period and the universal cover}\label{sec:common}

Assume henceforth that $n\ge4$. For a Riemannian $n$-manifold $Y$ let
$SY=\{(x,v)\in TY:|v|=1\}$, and identify it with the unit cotangent
bundle $S^*Y$ by the metric. Write
\[
 G_Y^t(x,v)=(\gamma_v(t),\dot\gamma_v(t)),\qquad
 \gamma_v(0)=x,\quad\dot\gamma_v(0)=v .
\]
A \emph{common period} $T>0$ means $G_Y^T=\Id$ on all of $SY$.
If $G_Y^Tv=v$ we write $H_T(v)$ for parallel transport on $T_xY$
along this closed geodesic. It is orthogonal and fixes $v$. Its action
on forms, after metric identification and complexification, is
$\Lambda^p H_T(v)$.

\subsection{The half-wave group}
Let $U_p^Y(t)=\exp(-\ii t\sqrt{\Delta_{p,Y}})$. Every eigenform on
$\mathbb{RP}^{n}$ lifts to the sphere with the same eigenvalue. For $0<p<n$ the
positive eigenvalues on the sphere lie in the two families
\begin{equation}\label{eq:branches}
 (j+p)(j+n-p-1),\qquad (j+p-1)(j+n-p),\qquad j=1,2,\ldots
\end{equation}
by \cite[Theorem 4.2]{IT}, see also \cite[Theorem 4.11]{Beitz}.
In degrees $0,n$ the positive spectrum on the sphere is given by
$j(j+n-1)$, $j\ge1$. No restriction on the antipodal parity of $j$
is needed. Every branch has square roots
$j+(n-1)/2+O(j^{-1})$. Consequently the hypothesis gives
\begin{equation}\label{eq:compact}
 U_p^M(2\pi)-(-1)^{n-1}\Id\quad\text{compact on }L^2(\Lambda^pT^*M\otimes\C).
\end{equation}
Indeed, in an orthonormal eigenbasis the diagonal entries of the
difference tend to zero, so the truncations converge in operator norm.

\begin{lemma}\label{lem:egorov}
Let $Y$ be a closed Riemannian $n$-manifold, $0\le p\le n$, and $T>0$.
Suppose $U_p^Y(T)-z\Id$ is compact for some $z\in\C$ with $|z|=1$.
Then $G_Y^T=\Id$. If $0<p<n$, one also has $H_T(v)=I$ for every
$v\in SY$.
\end{lemma}
\begin{proof}
Write $U=U_p^Y$ and let $B$ be a classical pseudodifferential operator
of order zero on the form bundle with principal symbol $b$ on $S^*Y$.
The bundle Egorov formula \cite[Propositions 3.2 and 3.3]{JS} gives
\begin{equation}\label{eq:eg}
 \sigma_0(U(-t)BU(t))(v)
  =\tau_t(v)^{-1} b(G_Y^tv)\tau_t(v),
\end{equation}
where $\tau_t$ denotes parallel transport on the form bundle.

For clarity, this formula modulo compact operators follows directly
from the symbol equation. On half-densities, in normal coordinates and
a unitary frame with connection $\nabla=\dd+\omega$, the subprincipal
symbol of $\nabla^*\nabla+V$ is $-2\ii\omega(\xi^\sharp)$.
The Weitzenb\"ock endomorphism $V$ has order zero. The identity
$\operatorname{sub}(P^2)=2|\xi|\operatorname{sub}(P)$ for the positive
pseudodifferential square root $P$ gives its subprincipal symbol
$-\ii\omega(\xi^\sharp/|\xi|)$. One may add the projection onto the
kernel before taking the root, which changes the propagator by a
smoothing operator. The principal symbol of
$\ii[\sqrt{\Delta_{p,Y}},B]$ is therefore
$H_{|\xi|}b+[\omega(v),b]$, where $H_{|\xi|}$ denotes the Hamiltonian
vector field of $|\xi|$. Solving this transport equation gives the
right side of \eqref{eq:eg}. Quantizing the solution and differentiating
the conjugated family leaves an order $-1$ error, whose time integral
after unitary conjugation is compact. This proves the version required
here.

By the assumption $U(-T)BU(T)-B$ is compact. A compact operator of
order zero has zero principal symbol, as one sees by testing on
weakly null oscillatory sections $\exp(\ii\lambda x\cdot\xi)u(x)$ in a
chart and letting $\lambda\to\infty$. Taking $b$ to be an arbitrary
scalar symbol times the identity in \eqref{eq:eg} shows that every
smooth function on $S^*Y$ is invariant under $G_Y^T$. Such functions
separate points. Now we can prescribe $b(v)$ to be any endomorphism
of a given fiber. It follows that $\tau_T(v)=\Lambda^p H_T(v)$ is
central, hence scalar.

For an orthogonal transformation $H$ with eigenvalues
$\lambda_1,\ldots,\lambda_n$ over $\C$, the eigenvalues of
$\Lambda^p H$ are products of $p$ distinct indexed eigenvalues. For
$0<p<n$ one may compare the products containing either of two given
indices together with the same $p-1$ other indices. If all products
are equal then all $\lambda_j$ are equal. Orthogonal transformations
are diagonalizable over $\C$, and $H_T(v)v=v$. Thus $H_T(v)=I$.
\end{proof}

In particular,
\begin{equation}\label{eq:return}
 G_M^{2\pi}=\Id,\qquad
 H_{2\pi}(v)=I\quad\text{if }0<p<n .
\end{equation}
Only the first conclusion is needed outside the middle degree.

\subsection{Lifting the flow}
Let $\rho:X\to M$ be the universal Riemannian cover. Its deck group is
$\Gamma$. Use $\widetilde G^t=G_X^t$ on $SX$ and write $\widehat A$
for the restriction of $\dd A$ to $SX$ for an isometry $A$ of $X$.
When $G_M^T=\Id$, connectedness of $SX$ and uniqueness of lifting give
\begin{equation}\label{eq:lift}
       \widetilde G^T=\widehat A\quad\text{for some }A\in\Gamma .
\end{equation}
In fact, the two sides are lifts of $\dd\rho:SX\to SM$ and can be
made equal at one point by a unique deck transformation. Velocity
reversal $R(v)=-v$ satisfies $R\widetilde G^t R=\widetilde G^{-t}$
and commutes with $\widehat A$. Hence $A^2=\Id$ and
$\widetilde G^{2T}=\Id$. The lifted metric is complete. Any two points
can be joined by a geodesic and the shorter arc of its period-$2T$
parametrization has length at most $T$. Thus $X$ is compact by
Hopf--Rinow. In particular,
\begin{equation}\label{eq:q}
 q=|\Gamma|<\infty,\qquad \Vol(X)=qV_n/2 .
\end{equation}

The Bott--Samelson--McCleary theorem \cite[Theorem 1.1]{ALR} gives
the integral cohomology ring of a simply connected compact rank-one
symmetric space. Write
\begin{equation}\label{eq:ring}
 H^*(X;\Z)=\Z[x]/(x^{a+1}),\qquad |x|=d,\qquad ad=n .
\end{equation}
Here $a=1$ in the sphere case, and if $a>1$ then $d=2,4$ or $8$.
Thus odd $n$ forces a homology sphere. A simply connected integral
homology $n$-sphere is a homotopy sphere. Indeed, the first nonzero
higher homotopy group is in degree $n$ by Hurewicz, and a sphere map
representing a generator induces an integral homology equivalence.
The simply connected Whitehead theorem applies.

\begin{lemma}\label{lem:deck}
Suppose $n$ is even.
\begin{enumerate}
\item Every nonidentity deck transformation reverses orientation.
In particular, $q\le2$.
\item If $\widehat A=\widetilde G^s$ for an orientation-reversing
deck transformation $A$ and some $s$, then $X$ is a homotopy sphere.
\end{enumerate}
\end{lemma}
\begin{proof}
In \eqref{eq:ring} the degree $d$ is even. A deck transformation acts
by $A^*x=\epsilon x$, $\epsilon=\pm1$. For $A\ne\Id$ the Lefschetz
fixed point theorem gives $0=1+\epsilon+\cdots+\epsilon^a$. Therefore
$\epsilon=-1$ and $a$ is odd. The top class $x^a$ changes sign. The
orientation character is injective, proving the first assertion.

For the second, the path $t\mapsto\widetilde G^{ts}$ gives an isotopy
of $\Id$ to $\widehat A$. With $b:SX\to X$ the bundle projection,
$A\circ b=b\circ\widehat A\simeq b$. The Gysin sequence of the oriented
sphere bundle of $TX$ gives
\[
             H^{j-n}(X;\Z)\longrightarrow H^j(X;\Z)
                \xrightarrow{\,b^*\,} H^j(SX;\Z).
\]
Thus $b^*$ is injective for $j<n$, and $b^*A^*=b^*$ forces $A^*$
to be the identity below the top degree. If $d<n$ it would also fix
$x^a$, contradicting orientation reversal. Hence $d=n$ and $a=1$.
\end{proof}

\section{A trace at half of a common period}\label{sec:trace}

This section proves the trace statement needed in both degree ranges.
A spectral cutoff makes the calculation finite for each value of the
small parameter. We keep track of the phase by applying stationary
phase to a polygonal energy. This is a version of the clean trace
calculation of \cite{DG}. We give the details because cancellation
between different fixed components is decisive in the middle degree.

Let $Y$ be a closed connected Riemannian $n$-manifold and fix
$0\le p\le n$. Suppose $T>0$ satisfies $G_Y^{2T}=\Id$ and put
$F_T=\Fix(G_Y^T)\subset SY$. The map
$G_Y^T$ is an involution. Averaging an auxiliary metric on $SY$ makes
it an isometry. Its exponential map identifies the fixed set locally
with the fixed linear subspace of the derivative. Thus $F_T$ is a
finite union of compact smooth components, with
$T_vF_T=\ker(\dd G_Y^T(v)-I)$ at every fixed vector. Every component
has dimension less than $2n-1$ unless $G_Y^T=\Id$, since $SY$ is
connected.

The possible positive closed-geodesic lengths are discrete. Indeed each
least period is $2T/j$ for some positive integer $j$ and is bounded below
by the injectivity radius. Thus only finitely many least periods occur,
and all lengths are their positive integral multiples. Choose a compact
interval $K\subset(0,\infty)$ containing $1$ in its interior such that
$\{T\sqrt u:u\in K\}$ contains no closed-geodesic length other than
possibly $T$. Choose a nonnegative $\chi\in C^\infty_c((0,\infty))$
equal to one near $1$ with $\supp\chi\subset\operatorname{int}K$.
The argument of $\chi$ represents squared speed. The interval, cutoff
and subdivision below may be chosen simultaneously for any finite
list of manifolds with common period $2T$.

For a geodesic with $G_Y^Tv=v$, define $i_T(v)$ to be the index of
the periodic energy form
\begin{equation}\label{eq:index}
 \mathcal I_T(W,W)=\int_0^T\big(|D_tW|^2-
       \langle\Rm(W,\dot\gamma)\dot\gamma,W\rangle\big)\,\dd t
\end{equation}
on $H^1$ fields satisfying $W(T)=W(0)$. Here $D_t$ denotes covariant
differentiation and the curvature convention gives
$D_t^2J+\Rm(J,\dot\gamma)\dot\gamma=0$ for Jacobi fields.
The index is the maximal dimension of a subspace on which the form
is negative definite. The tangential part has index zero and kernel
the constant multiples of $\dot\gamma$.

\begin{proposition}\label{prop:trace}
Fix a sufficiently large integer $N\ge2$ independently of $h$.
Put $\delta=T/N$ and, for $h>0$, set
\[
 Z_Y(h)=\Tr\!\left[\left(
       e^{-\ii\delta h\Delta_{p,Y}/2}\chi(h^2\Delta_{p,Y})
                          \right)^N\right].
\]
If $F_T$ is empty, $Z_Y(h)=O(h^\infty)$ as $h\downarrow0$, meaning a
bound by each positive power of $h$. Otherwise let $f$ be the largest
dimension of a component of $F_T$. The index $i_T$ is constant on each
component $C$, with value $i_C$, and there are strictly positive smooth
densities $\dd\mu_C$ such that
\begin{equation}\label{eq:trace}
 \lim_{h\downarrow0}(2\pi h)^{f/2}
 e^{-\ii T/(2h)+\ii\pi f/4}Z_Y(h)
  =\sum_{\dim C=f}\ii^{-i_C}
       \int_C\tr\!\left(\Lambda^pH_T(v)\right)\,\dd\mu_C(v).
\end{equation}
\end{proposition}

\begin{proof}
\emph{Short segments.}
Put $D=\Delta_{p,Y}$, $P_h=h^2D/2$. The principal Hamiltonian of
$P_h$ is $p_0(x,\xi)=|\xi|_x^2/2$. We use the short-time construction
and the smooth functional calculus of semiclassical analysis
\cite[Chapters 10 and 14]{Zworski}. Take $N$ large enough that
$\delta\sqrt{\max K}<\operatorname{inj}(Y)$ and that $\delta$ lies
within the time interval of the local construction in each of a finite
collection of charts covering $Y$, uniformly for squared speeds in $K$.
On the short-geodesic region the kernel of
$e^{-\ii\delta P_h/h}\chi(2P_h)$ relative to Riemannian volume has the form
\begin{equation}\label{eq:kernel}
 (2\pi h)^{-n/2}e^{\ii\,\mathrm{dist}(x,y)^2/(2\delta h)-\ii\pi n/4}
                 a_\delta(x,y;h),
\end{equation}
modulo a smooth $O(h^\infty)$ kernel. The amplitude has a full smooth
expansion in nonnegative integral powers of $h$, with leading term
\begin{equation}\label{eq:amp}
 c_\delta(x,y)\,
 \chi\!\left(\frac{\mathrm{dist}(x,y)^2}{\delta^2}\right)
 \tau_{y\to x},\qquad c_\delta(x,y)>0 .
\end{equation}
Here $\tau_{y\to x}$ is form parallel transport along the minimizing
segment. The amplitude may be supported where this segment is unique
and the squared speed lies in a small neighborhood of $\supp\chi$
contained in $\operatorname{int}K$.

We recall the derivation to specify the bundle factor and signs.
In a coordinate patch, on half-densities, the initial kernel is an
oscillatory integral with phase $(x-y)\cdot\eta$, prefactor
$(2\pi h)^{-n}$ and principal amplitude $\chi(|\eta|_x^2)I$. The
scalar functional calculus gives the same leading symbol on this
bundle because the leading inverse in the resolvent construction is
$(z-|\eta|_x^2)^{-1}I$. Successive inverse symbols involve powers of
this denominator, hence give derivatives of $\chi$ in the smooth
functional calculus. Their support remains in the same speed shell.

For small positive time $s$ solve the Hamilton--Jacobi equation
\[
 \partial_s S+p_0(x,\partial_xS)=0,\qquad S(0,x,\eta)=x\cdot\eta .
\]
The kernel phase becomes $S(s,x,\eta)-y\cdot\eta$. With
$w=\partial_\xi p_0(x,\partial_xS)$ the leading amplitude solves
\[
 \left(\partial_s+w\cdot\partial_x+
                \tfrac12\operatorname{div}_x w+\omega(w)\right)a_0=0
\]
in a local half-density trivialization, with coordinate divergence.
The divergence gives a positive real factor, while $\omega(w)$ gives
parallel transport. Higher transport equations have the same left
side with known inhomogeneous terms. One works with smaller patches
whose trajectories stay in a larger chart for the time interval,
and a nonnegative partition of the initial symbol. Rapid decay off
the propagated support follows by integration by parts.

Solving the transport equations to all orders and summing the amplitudes
asymptotically gives a parametrix $Q_h(s)$. The kernels of
\[
 Q_h(0)-\chi(2P_h)
 \quad\text{and}\quad
 (\ii h\partial_s-P_h)Q_h(s)
\]
are $O(h^\infty)$ in every fixed Sobolev norm on $Y\times Y$, uniformly
for $0\le s\le\delta$. Indeed, any fixed number of derivatives of the
oscillatory factors costs only a fixed power of $h^{-1}$. To apply
Duhamel's formula, use the Sobolev scale defined by
$1+D_x+D_y^\vee$, where $D_x$ acts in the first variable and $D_y^\vee$
is the transpose of $D$ acting on the dual form bundle in the second
variable.
The propagator in the first variable commutes with this operator and
is unitary in that scale. The factor $h^{-1}$ in Duhamel's formula
preserves the $O(h^\infty)$ bound. Sobolev embedding gives the smooth
kernel remainder with all derivatives in both variables.

At $s=\delta$, a critical point $\partial_\eta S=y$ on the amplitude
support corresponds to the unique short geodesic from $y$ to $x$.
The critical value is its kinetic action
$\mathrm{dist}(x,y)^2/(2\delta)$. The Hessian in $\eta$ is
$-\delta g^{-1}(x)+O(\delta^2)$, negative definite on the compact
frequency support for $\delta$ small. Stationary phase therefore
contributes $e^{-\ii\pi n/4}$ times a positive determinant factor.
Returning from half-densities to Riemannian volume contributes only
positive factors. This proves \eqref{eq:kernel} and \eqref{eq:amp}.

\emph{The critical manifolds.}
Compose $N$ copies, take the fiber trace and integrate on the diagonal.
Terms containing a remainder are still $O(h^\infty)$ since $N$ is
fixed and the other kernels grow at most polynomially in $h^{-1}$.
With $x_N=x_0$, the phase on the resulting region in $Y^N$ is
\[
 \Phi(x_0,\ldots,x_{N-1})
 =\frac1{2\delta}\sum_{j=0}^{N-1}\mathrm{dist}(x_{j+1},x_j)^2 .
\]
Its differential at a vertex is the metric dual of the incoming
velocity minus the outgoing velocity. Thus a critical polygon is a
smooth periodic geodesic run at constant speed. The support condition
forces speed one. The critical set is parametrized by $v\in F_T$
through $x_j=\gamma_v(j\delta)$. Its inverse recovers the initial
velocity from the first segment. The critical value is $T/2$ and
the trace of the leading amplitude is a strictly positive weight
times $\tr\Lambda^p H_T(v)$.

\emph{Hessian and phase.}
Interpolate the vertex variations by Jacobi fields on each segment.
The Hessian of $\Phi$ is \eqref{eq:index} restricted to these
piecewise Jacobi fields. To see that the full index and nullity are
preserved, subtract the interpolation from any periodic $H^1$ field.
The remainder vanishes at every vertex. It is orthogonal to the
interpolation for the index form by integration by parts, and its
index form is positive definite by the absence of conjugate points
on the short segments. The kernel therefore consists precisely of
periodic Jacobi fields with matching derivatives at the endpoints.
A tangential Jacobi field has the form $(a+bt)\dot\gamma$ and
periodicity forces $b=0$. The normal Jacobi data and the constant
tangential field now identify the kernel with
$\ker(\dd G_Y^T-I)$ on the unit tangent bundle. Thus the kernel is
the tangent space of the fixed component. This proves cleanness and
also local constancy of the index along the component.

For a component of dimension $f_C$ the transverse signature is
$nN-f_C-2i_C$. Clean stationary phase, obtained by ordinary stationary
phase in the normal variables, multiplies the prefactor in
\eqref{eq:kernel} to the $N$th power by
\[
 (2\pi h)^{(nN-f_C)/2}
       \exp\big(\ii\pi(nN-f_C-2i_C)/4\big)
\]
and by a positive reciprocal square root of an absolute Hessian
determinant. The resulting phase factor apart from $e^{\ii T/(2h)}$
is $e^{-\ii\pi f_C/4}\ii^{-i_C}$. The remaining positive factors
define the density $\dd\mu_C$. Only components of maximal dimension
survive the normalization in \eqref{eq:trace}. If there is no critical
point, repeated integration by parts gives the claimed rapid decay.
\end{proof}

\begin{lemma}[Index parity at a common period]\label{lem:parity}
If $G_Y^T=\Id$, then for every $v\in SY$
\begin{equation}\label{eq:indexorientation}
            (-1)^{i_T(v)}=(-1)^{n-1}\det H_T(v).
\end{equation}
\end{lemma}
\begin{proof}
Every normal Jacobi field has periodic position and derivative at a
common period, since the linearized unit-speed flow is the identity.
Together with constant multiples of the velocity they realize every
possible common endpoint value. Subtracting such a field places any
periodic variation in the Dirichlet space of fields vanishing at both
endpoints. The subtracted field belongs to the kernel of the periodic
form. Thus the periodic and Dirichlet indices coincide.

In parallel normal coordinates write $B(t)$ for the Jacobi matrix
with $B(0)=0$, $B'(0)=I_{n-1}$. We have $B(T)=0$ and
$B'(T)=H_T(v)^{-1}|_{v^\perp}$ because the terminal data in the
original tangent space return unchanged. At an interior zero of
$\det B$, the Wronskian identity $B^tB'=(B')^tB$ implies that $B'$
maps $\ker B$ into $(\im B)^\perp$. This map is injective by uniqueness
for the Jacobi equation and the dimensions agree. Expansion in bases
adapted to the kernel and image shows that $\det B$ vanishes to
order $\dim\ker B$. The sign therefore changes by $(-1)^{\dim\ker B}$.
The initial sign is positive. The sign just before $T$ is
$(-1)^{n-1}\det H_T(v)$ since $H_T(v)$ fixes $v$. The fixed-endpoint
Morse index theorem \cite[Theorem 15.1]{Milnor} counts the interior
conjugate instants with these multiplicities, proving
\eqref{eq:indexorientation}.
\end{proof}

\section{Degrees away from the middle}\label{sec:other}

Suppose $2p\ne n$. For a geodesic on $\mathbb{RP}^{n}$ lift the first $\pi$ units
of time to a great semicircle. The velocity changes to its negative,
and a normal vector perpendicular to the plane of the semicircle is
constant in the ambient Euclidean space. The antipodal differential
identifies the endpoints. Hence $H_\pi^{\mathbb{RP}^{n}}=1\oplus(-I_{n-1})$ and
\begin{equation}\label{eq:modelcharacter}
 \tr\Lambda^pH_\pi^{\mathbb{RP}^{n}}
  =(-1)^p\left(\binom{n-1}p-\binom{n-1}{p-1}\right)
  =(-1)^p\binom np\frac{n-2p}{n}.
\end{equation}
The index at $\pi$ is zero. In a parallel frame normal periodic fields
have antiperiodic components $w$ on $[0,\pi]$. Their Fourier modes
have frequencies $2j+1$ for $j\in\Z$, so
$\int|w'|^2\ge\int|w|^2$. This is precisely the nonnegativity of
the normal index form in curvature one.

Apply Proposition~\ref{prop:trace} at $T=\pi$ to $M$ and $\mathbb{RP}^{n}$ with
the same $N$ and cutoff. These traces agree for every $h$ by spectral
calculus. On $\mathbb{RP}^{n}$ the normalized limit for $f=2n-1$ is nonzero by
\eqref{eq:modelcharacter}. A proper fixed set on $M$ would give zero
with that normalization. We have proved
\begin{equation}\label{eq:halfdown}
                          G_M^\pi=\Id .
\end{equation}
There is now only one connected fixed component on $M$. Its character
is real, and the normalized limit must equal the nonzero real model
limit. Thus $\ii^{-i_\pi}$ is real and $i_\pi$ is even.
Lemma~\ref{lem:parity} gives
\begin{equation}\label{eq:orient}
                  \det H_\pi(v)=(-1)^{n-1}.
\end{equation}

For even $n$ this determinant is $-1$. A loop lifting to a closed
loop on the oriented manifold $X$ preserves orientation. More precisely,
its orientation character on $M$ equals the orientation sign of the
deck transformation relating the two endpoints of its lift, because
$\rho$ is a local isometry. Hence the transformation $A$ in
\eqref{eq:lift} for $T=\pi$ reverses orientation. Lemma~\ref{lem:deck}
now gives $q=2$ and shows that $X$ is a homotopy sphere.

\subsection{A volume congruence for odd-dimensional spheres}

For odd $n$ the cover is already a homotopy sphere, but
\eqref{eq:orient} gives no information about the degree. The volume
identity for a sphere with equal prime periods, recorded in
\cite[p.~282]{Wilking}, would give that degree at once. We prove
directly the weaker congruence that suffices. Its proof does not
require that distinct directions at a point give distinct oriented
geodesics.

We recall the contact normalization, also used in Section~\ref{sec:degree}.
On $SY$ let $\alpha_v(W)=\langle v,\dd b_v(W)\rangle$, where $b:SY\to Y$
is projection. The generator $Z$ of the geodesic flow satisfies
$\alpha(Z)=1$ and $\iota_Z\dd\alpha=0$. There is a natural orientation
for which
\begin{equation}\label{eq:contactvolume}
 \int_{SY}\alpha\wedge(\dd\alpha)^{n-1}
       =(n-1)!\,V_{n-1}\Vol(Y),\qquad
 (n-1)!\,V_{n-1}V_n=2(2\pi)^n .
\end{equation}
Indeed, in a horizontal and vertical orthonormal splitting at $v$,
$\alpha$ is the covector dual to the flow, and $\dd\alpha$ pairs the
$n-1$ normal horizontal vectors with the corresponding vertical ones
up to sign. The second identity follows from the unit sphere volume
formula.

\begin{lemma}\label{lem:odd}
Let $X$ be a Riemannian homotopy sphere of odd dimension $n=2s+1\ge5$.
Assume all unit-speed geodesics have the same least period $L$.
Then
\[
             2\frac{\Vol(X)}{V_n}\left(\frac{2\pi}{L}\right)^n
                           \equiv 2\pmod4 .
\]
In particular the quantity on the left is an integer.
\end{lemma}
\begin{proof}
The circle acts freely on $SX$ by geodesic flow, with angle $\theta$
acting for time $L\theta/(2\pi)$. The quotient
$c:SX\to Q$ is the smooth space of oriented geodesics. The form
$\dd\alpha$ descends to a symplectic form on $Q$ because its kernel
is exactly the flow direction. Let $e\in H^2(Q;\Z)$ be the Euler
class, choosing its sign so its real image is represented downstairs
by the descent of $\dd\alpha/L$. This follows from the connection
form $(2\pi/L)\alpha$. Integrating first along the circles and using
\eqref{eq:contactvolume} gives Weinstein's formula \cite[\S2]{Weinstein}
\begin{equation}\label{eq:wein}
 \left|\langle e^{2s},[Q]\rangle\right|
  =L^{-n}\int_{SX}\alpha\wedge(\dd\alpha)^{n-1}
  =2\frac{\Vol(X)}{V_n}\left(\frac{2\pi}{L}\right)^n.
\end{equation}

Put $D=2s=n-1$ and use integral cohomology, as in the calculation
of Yang \cite{Yang}. Since $\chi(X)=0$,
the Euler class of $TX$ vanishes. The Gysin sequence of $SX\to X$
gives $H^j(SX)=0$ for $0<j<D$ and identifies $H^D(SX)$ with $\Z$
by restriction to a fiber $S_xX$. The circle Gysin sequence gives,
successively, $H^{2j}(Q)=\Z e^j$ for $2j<D$, vanishing odd groups
below $D$, and
\[
 0\longrightarrow\Z e^s\longrightarrow H^D(Q)
           \xrightarrow{c^*} H^D(SX)\longrightarrow0 .
\]
Choose a basis $(e^s,u)$ with $c^*u$ restricting to the positive
generator on $S_xX$. Let $f:S_xX\to Q$ be the restriction of $c$ and
$y$ the Poincar\'e dual of $f_*[S_xX]$. The pullback circle bundle
by $f$ has a section supplied by the original unit vector. Thus
$f^*e=0$, and the pairings of $y$ with this basis are $(0,1)$.
The intersection matrix $C$ in the basis is symmetric and unimodular.
Consequently
\begin{equation}\label{eq:lattice}
 \langle y^2,[Q]\rangle=(C^{-1})_{22}
       =\frac{\langle e^{2s},[Q]\rangle}{\det C}.
\end{equation}

The map $f$ is an immersion, since a vertical vector tangent to $S_xX$
cannot be a nonzero multiple of the geodesic vector field. It is
Lagrangian, because $\alpha$ restricts to zero on the fiber and
$\dim S_xX=\frac12\dim Q$. The symplectic pairing identifies its
normal bundle with $T^*S_xX$. Up to orientation sign its normal Euler
number is therefore $\chi(\sphere^D)=2$.

Reversal induces a free involution $r$ on $Q$. Equality of a geodesic
with its reverse up to translation would give
$\gamma(t)=\gamma(t_0-t)$, impossible by differentiation at $t_0/2$.
The immersion satisfies $f(-v)=r f(v)$. We may make it self-transverse
by a small equivariant regular homotopy. Indeed, perturb the descended
immersion $\mathbb{RP}^{D}\to Q/\langle r\rangle$ by multijet transversality
to the diagonal on pairs of distinct points \cite[Chapter II]{GG}, and
lift the homotopy from $S_xX$ starting at $f$. Triple points are
avoided by dimension. There are only finitely many double points
by transversality and compactness, since an immersion is locally
injective and hence pairs cannot accumulate on the source diagonal.
A sufficiently small $C^1$ perturbation stays immersive. Equivariance
persists by uniqueness of lifting. Antipodal points cannot have the
same image, and the transverse double points downstairs lift in pairs.
Equivalently, reversal acts freely on unordered pairs of distinct
preimages with a common image. Hence their number is even.

In the self-intersection formula \cite{Herbert} for an immersion
transverse to itself from an oriented even-dimensional
manifold in twice its dimension, the self-intersection number is
the normal Euler number plus twice the signed double-point count.
This follows by pushing one copy slightly along a generic normal
section. Zeros of the section contribute the Euler number, and each
pair of crossing sheets contributes two intersections of the same
sign, since $D$ is even. Both the normal Euler number and the homology
class are unchanged by the regular homotopy. We conclude that
$\langle y^2,[Q]\rangle\equiv2\pmod4$. Equations
\eqref{eq:lattice} and \eqref{eq:wein} prove the claim.
\end{proof}

\subsection{The odd-dimensional cover}
Now $n\ge5$ is odd. The homotopy sphere $X$ is homeomorphic to
$\sphere^n$ by the generalized Poincar\'e theorem \cite{Smale}.
Radeschi--Wilking \cite[Theorem A]{RW} gives a common \emph{least}
period $L$ for all its unit-speed geodesics. By
\eqref{eq:lift} and \eqref{eq:halfdown}, $\widetilde G^{2\pi}=\Id$,
so $2\pi=kL$ for some positive integer $k$. Applying
Lemma~\ref{lem:odd} and \eqref{eq:q} yields
\begin{equation}\label{eq:odddegree}
                              q k^n\equiv 2\pmod4.
\end{equation}
In particular $q$ is even and $k$ is odd. We will determine $q$
exactly after applying metric rigidity. The congruence alone does
not determine the odd factor of $q$.

\section{The middle degree on the universal cover}\label{sec:middle}

Suppose $n=2m\ge4$ and $p=m$. Equation~\eqref{eq:modelcharacter}
now vanishes. We will instead show
\begin{equation}\label{eq:desired}
                 \Fix(\widetilde G^\pi)=\varnothing .
\end{equation}
This assertion concerns the universal cover. It is compatible with a
return at time $\pi$ at every vector downstairs.

\subsection{The lifted spectrum and spin structure}
By Lemma~\ref{lem:deck}, $q=1$ or $2$. In the latter case the
nontrivial deck transformation $A$ reverses orientation. Choose an
orientation on $X$. The Hodge star on middle forms commutes with
$\Delta_{m,X}$ and satisfies
\[
                        A^* * = - * A^* .
\]
Thus on each eigenspace, including the kernel, the star is an isomorphism
between the invariant and anti-invariant subspaces. The invariant
subspace is the pullback from $M$, by descent of ordinary forms.
The same reasoning applies to $\sphere^{2m}\to\mathbb{RP}^{2m}$.
Consequently for every $\lambda\ge0$ the multiplicities satisfy
\begin{equation}\label{eq:halfmult}
  \operatorname{mult}_X(\lambda)
     =q\operatorname{mult}_M(\lambda)
     =\frac q2\operatorname{mult}_{\sphere^{2m}}(\lambda)
                  \qquad\text{in degree }m .
\end{equation}
This includes $q=1$ since then $X=M$. The calculation is the
halving argument of Gordon--Rossetti \cite{GR}. Equation~\eqref{eq:halfmult} and the
spacing in \eqref{eq:branches} give the compactness in
\eqref{eq:compact} directly on $X$. Lemma~\ref{lem:egorov} gives
\begin{equation}\label{eq:coverreturn}
               \widetilde G^{2\pi}=\Id,\qquad H^X_{2\pi}(v)=I
                                    \quad(v\in SX).
\end{equation}
Take $T=\pi$ in Proposition~\ref{prop:trace}, with a common cutoff
and subdivision for $X$ and $\sphere^{2m}$. Since the round sphere
has no closed-geodesic length near $\pi$, \eqref{eq:halfmult} implies
\begin{equation}\label{eq:smooth}
       Z_X(h)=(q/2)Z_{\sphere^{2m}}(h)=O(h^\infty).
\end{equation}

\begin{lemma}\label{lem:spin}
The oriented manifold $X$ admits a spin structure.
\end{lemma}
\begin{proof}
By \eqref{eq:halfmult} the middle Betti number of $X$ is zero.
Therefore the exponent $a$ in \eqref{eq:ring} is odd, since if it
were even the class $x^{a/2}$ would be a nonzero class in degree $m$.
The cohomology in \eqref{eq:ring} is torsion-free. If $d>2$ then
$H^2(X;\F_2)=0$. It remains to consider $d=2$, with
$u=x\bmod 2$. The properties of Steenrod squares give
$\mathrm{Sq}^1u=0$ since $u$ lifts integrally, and
$\mathrm{Sq}^2u=u^2$. The Cartan formula gives
\[
               \mathrm{Sq}^2(u^{a-1})=(a-1)u^a=0 .
\]
The class $u^{a-1}$ generates $H^{n-2}(X;\F_2)$. The Wu formula
\cite[\S11]{MS} identifies this operation paired against $[X]$
with pairing against $v_2=w_2+w_1^2=w_2$, since $X$ is oriented.
Poincar\'e duality gives $w_2(TX)=0$ in both cases. This is the
obstruction to lifting the oriented frame bundle to $\Spin(n)$
\cite[Chapter II]{LM}.
\end{proof}

\subsection{The sign of the holonomy trace}
Let $F=\Fix(\widetilde G^\pi)$. At $v\in F$ the map $H=H_\pi^X(v)$
satisfies $H^2=I$ by \eqref{eq:coverreturn}. It is orientation
preserving. Write $2b(v)$ for the multiplicity of $-1$.

\begin{lemma}\label{lem:sign}
If $F$ is nonempty, $\tr\Lambda^m H_\pi^X(v)$ is nonzero and has the
same sign at every $v\in F$, including points on different components.
\end{lemma}
\begin{proof}
Fix a spin structure as in Lemma~\ref{lem:spin} and lift the
Levi-Civita connection. In view of \eqref{eq:coverreturn}, parallel
transport in the spin frame bundle around any length-$2\pi$ geodesic
is multiplication by an element of $\ker(\Spin(n)\to SO(n))=\{1,-1\}$.
This element is central and independent of the initial spin frame.
It depends continuously on $v\in SX$, and hence is a single sign
$\sigma$ on the connected manifold $SX$.

For $v\in F$ the full loop is a double traversal. Choose an orthonormal
basis of the negative eigenspace of $H$, denoted
$e_1,\ldots,e_{2b}$, with $b=b(v)$. Its two possible spin lifts are
$\pm e_1\cdots e_{2b}$ in the Clifford convention $e_j^2=-1$.
Indeed the product of the corresponding reflections changes sign
on precisely this subspace. The square of either lift is
$(-1)^{2b(2b+1)/2}=(-1)^b$. Thus $(-1)^{b(v)}=\sigma$ on $F$.

The exterior trace can now be evaluated without an estimate.
In a basis diagonalizing $H$, it is the sum of $(-1)^{|I\cap B|}$
over the $m$-element subsets $I$ of a $2m$-element set, where $B$ is
the set of $2b$ negative indices. Sum this expression over all sets
$B$ of size $2b$. For a fixed $I$ the sum over $B$ is
\[
       [z^{2b}](1-z)^m(1+z)^m=(-1)^b\binom mb .
\]
Counting in the other order gives the central Krawtchouk identity
\begin{equation}\label{eq:kraw}
      \tr\Lambda^m H
       =(-1)^b\frac{\binom{2m}{m}\binom mb}{\binom{2m}{2b}} .
\end{equation}
All the binomial factors are positive. The claimed common sign follows.
\end{proof}

\subsection{The phases at half-period}
In addition to the sign of the integrand in \eqref{eq:trace}, we
must compare the coefficients $\ii^{-i_C}$ on different components.
We prove the particular iteration formula needed here. It is the
involutive case of Bott's iteration theory \cite{Bott}.

\begin{lemma}\label{lem:iteration}
If $\widetilde G^{2\pi}=\Id$ and $C$ is a connected component of
$\Fix(\widetilde G^\pi)$, then for $v\in C$
\begin{equation}\label{eq:iteration}
                 i_{2\pi}(v)=2i_\pi(v)+\dim C-n .
\end{equation}
In particular the components of the same dimension have the same
periodic index at $\pi$.
\end{lemma}
\begin{proof}
Write $D=n-1$. The space of normal Jacobi initial data is a real
$2D$-dimensional symplectic space with the Wronskian pairing.
Let $P$ take these data from $0$ to $\pi$. Then $P^2=I$, so its
eigenspaces $E_+$ and $E_-$ for $1,-1$ are symplectically orthogonal
and each is symplectic. Write $\nu_\pm=\dim E_\pm$. The flow direction
accounts for the one remaining fixed vector of the linearized flow
on the unit tangent bundle. Cleanness therefore gives
\[
                     \nu_+=\dim C-1,\qquad \nu_-=2D-\nu_+ .
\]

For $0\le\theta\le\pi$ complexify the normal index form on
$[0,\pi]$ and impose $W(\pi)=e^{\ii\theta} W(0)$. Denote the complex
negative index by $j(\theta)$. Integration by parts shows that kernel
fields are Jacobi fields satisfying also
$D_t W(\pi)=e^{\ii\theta}D_t W(0)$. The kernel thus corresponds to the
$e^{\ii\theta}$-eigenspace of $P$ over $\C$. There is no kernel
for $0<\theta<\pi$ and the index is constant on this interval.
At $0,\pi$ the respective nullities are $\nu_+,\nu_-$.

We detail the behavior at each endpoint $\theta_0$. Identify nearby
domains by $W(t)\mapsto e^{\ii(\theta-\theta_0)t/\pi}W(t)$.
Use a Hermitian product linear in its first variable. Differentiating
the pulled-back form at $\theta_0$ on two kernel fields $U,V$ gives
\[
 \frac{\ii}{\pi}\int_0^\pi
   \big(\langle U,D_t V\rangle-\langle D_tU,V\rangle\big)\,\dd t .
\]
The integrand is constant by the Jacobi equation before multiplication
by $\ii/\pi$. The derivative is therefore $\ii$ times the complex
sesquilinear extension of the real Wronskian on $E_+$ or $E_-$.
It is a nonsingular Hermitian form with equal positive and negative
dimensions, as is seen in a real symplectic basis.

For precision, in the fixed $H^1$ domain the forms are smooth families
of bounded self-adjoint Fredholm forms, a positive $H^1$ metric plus
compact lower-order terms. The restriction to the orthogonal complement
of the kernel is invertible at $\theta_0$ and remains so nearby.
Eliminating the off-diagonal blocks by a congruence changes the kernel
block only by $O((\theta-\theta_0)^2)$, because both off-diagonal
blocks vanish at $\theta_0$. The first derivative just computed
therefore determines the signs of the small eigenvalues. Approaching
from inside the interval adds exactly half the endpoint nullity to
the endpoint index. Consequently
\begin{equation}\label{eq:balance}
                   j(0)+\nu_+/2=j(\pi)+\nu_-/2 .
\end{equation}

On the doubled loop, translation by $\pi$ is an involution of the
periodic field space preserving the form. Its two eigenspaces are
obtained by periodic and antiperiodic extension from the first half.
The form on each is twice the original half-interval form. Real
indices are unchanged when counted as complex indices after
complexification, and tangential fields contribute no negative
directions. Hence $i_{2\pi}=j(0)+j(\pi)$ and $i_\pi=j(0)$.
Using \eqref{eq:balance} gives
$i_{2\pi}=2i_\pi+\nu_+-D$, as claimed. The index $i_{2\pi}$ is
constant on $SX$ because the nullity at the common period is constant
and $SX$ is connected. This proves the last assertion.
\end{proof}

\begin{proposition}\label{prop:nofix}
For the universal cover in the middle-degree case,
$\Fix(\widetilde G^\pi)=\varnothing$.
\end{proposition}
\begin{proof}
If there were fixed vectors, take the components of largest dimension.
By Lemma~\ref{lem:iteration} the factors $\ii^{-i_C}$ in
\eqref{eq:trace} agree on these components. By Lemma~\ref{lem:sign}
the integrals are real, nonzero and of the same sign. Their sum with
the common phase is nonzero. This contradicts \eqref{eq:smooth}.
\end{proof}

\section{An equivariant degree calculation}\label{sec:degree}

Continue with $n=2m$. The periods of the flow on $SX$ form a closed
subgroup of $\R$ containing $2\pi$ and containing no sufficiently
small positive time. Let $L$ be its positive generator and write
\begin{equation}\label{eq:effective}
 2\pi=kL,\qquad g_\theta=\widetilde G^{L\theta/(2\pi)}
                              \quad(\theta\in\R/2\pi\Z).
\end{equation}
These rotations give an effective circle action on $SX$. The integer
$k$ must be odd, for otherwise $\widetilde G^\pi=\Id$.
Thus $g_\pi=\widetilde G^\pi$ has no fixed vector by
Proposition~\ref{prop:nofix}. Each stabilizer is a finite cyclic group
of odd order, since an even-order subgroup contains $g_\pi$. These
orders are bounded by $L/\operatorname{inj}(X)$ because the prime
period at a vector of stabilizer order $h_0$ is $L/h_0$.
Fix an odd positive integer $\ell$ divisible by all the stabilizer
orders, for instance their least common multiple.

\begin{proposition}\label{prop:degree}
Under the hypotheses just obtained, $q=2$, and for the nontrivial
deck transformation $A$ one has
\[
                    \widehat A=g_\pi=\widetilde G^{L/2}.
\]
\end{proposition}

\begin{proof}
We give the construction on $SX$ itself, so no smoothness of its
circle quotient is required.

\emph{The symmetries.}
Use the circle rotations $g_\theta$ and reversal $R(v)=-v$.
They satisfy $Rg_\theta R=g_{-\theta}$. In case $q=2$ include also
$\widehat A$, commuting with both. Let $K$ be the resulting compact
group, using the abstract semidirect product of the rotation circle
by reversal and, when present, a further direct factor of order two.
Act on the real vector space $\C^n$ by
\begin{equation}\label{eq:targetaction}
    g_\theta z=e^{\ii\ell\theta}z,\qquad
    Rz=\overline z,\qquad
    \widehat A z=-z\quad(q=2).
\end{equation}
These prescriptions satisfy the group relations.

Every stabilizer on $SX$ acts trivially on the entire target.
For a rotation this is the choice of $\ell$. A fixed vector of
$g_\theta R$ would give $\gamma(t)=\gamma(t_0-t)$ for some $t_0$.
As in the proof of Lemma~\ref{lem:odd}, differentiation at $t_0/2$
would contradict unit speed.
A fixed vector of $g_\theta\widehat A R$ would similarly give
$A\gamma(t)=\gamma(t_0-t)$, which at $t_0/2$ contradicts freeness of
$A$ on $X$. Finally, if $g_\theta\widehat A v=v$ and the rotation
stabilizer of $v$ has order $h_0$, then $g_{2\theta}v=v$ but
$g_\theta v\ne v$. Thus $\theta$ is an odd multiple of $\pi/h_0$
modulo $2\pi$. Since $\ell/h_0$ is odd, $e^{\ii\ell\theta}=-1$,
which cancels the sign of $\widehat A$ in \eqref{eq:targetaction}.

\emph{An equivariant sphere map.}
At a vector $v\in SX$, any prescribed $z\in\C^n$ is the value of a
smooth equivariant map. In fact the assignment $av\mapsto az$ on the
orbit $Kv$ is well defined by the stabilizer calculation. It is smooth
on the compact embedded orbit, so it extends smoothly to $SX$ by a
tubular neighborhood and a cutoff. Averaging this extension $F_0$ by
$\int_K a^{-1}F_0(a\,\cdot)\,\dd a$ with normalized Haar measure
gives an equivariant map with unchanged restriction to the orbit.
Choose maps giving a real basis at each point. Their values still
span nearby, so compactness yields a finite-dimensional real vector
space $\mathcal V$ of equivariant maps spanning every target fiber.

Fix $y=(1,0,\ldots,0)\in\sphere^{2n-1}\subset\C^n$ and let
$D_y=\{t y:t>0\}$ be the open ray. When $q=2$, put $B=g_\pi\widehat A$.
If $B\ne\Id$, average a metric on $SX$ over this involution.
As in Section~\ref{sec:trace}, $\Fix(B)$ is then a finite union of
smooth components, each of dimension less than $2n-1$ since $SX$
is connected.

For $S=SX$, and also for each such component $S$ when $q=2$ and
$B\ne\Id$, the evaluation map
\[
   \mathcal V\times S\longrightarrow\C^n,\qquad (F,v)\longmapsto F(v)
\]
is a submersion in the parameter directions. Thus we can choose a
single $F\in\mathcal V$ whose restriction to each $S$ is transverse
to both $\{0\}$ and $D_y$. Indeed, apply Sard's theorem to the
projections onto $\mathcal V$ of the inverse images of these two
submanifolds under each evaluation map. The common regular values
form a set of full measure and give the required transversality
\cite{Hirsch}.

Since $\dim SX=2n-1<2n$, the map $F$ has no zero. Transversality
to $D_y$ makes $y$ a regular value of
\[
                  \Psi=\frac{F}{|F|}:SX\longrightarrow\sphere^{2n-1}.
\]
If $q=2$ and $B\ne\Id$, every component of $\Fix(B)$ has dimension
smaller than the real codimension $2n-1$ of $D_y$. Transversality
on those components gives
\begin{equation}\label{eq:avoid}
                    \Psi^{-1}(y)\cap\Fix(B)=\varnothing .
\end{equation}

\emph{Computing the degree.}
Let $\beta=(2\pi/L)\alpha$ with $\alpha$ as in
\eqref{eq:contactvolume}, and let $W$ be the infinitesimal generator
of $g_\theta$. Then $\beta(W)=1$ and $\iota_W\dd\beta=0$.
On the unit sphere of $\C^n$ use the Hopf form
$\lambda=\operatorname{Im}\sum_j\overline z_j\,\dd z_j$. It evaluates
to one on the generator of ordinary scalar rotations and has integral
\begin{equation}\label{eq:hopf}
      \int_{\sphere^{2n-1}}\lambda\wedge(\dd\lambda)^{n-1}
            =\int_{\{|z|\le1\}}(\dd\lambda)^n
            =2^n n!\,\Vol(\mathbb B^{2n})=(2\pi)^n .
\end{equation}
Here the orientations are the contact orientation on $SX$ and the
usual boundary orientation of the complex unit ball, respectively.

By circle equivariance, $\Psi^*\lambda$ is invariant under $g_\theta$
and takes the value
$\ell$ on $W$. Put $\eta=\Psi^*\lambda-\ell\beta$ and
$\beta_s=\ell\beta+s\eta$, $0\le s\le1$. We have
$\eta(W)=0$ and $\iota_W\dd\beta_s=0$ by Cartan's formula.
Differentiation and Stokes' theorem on the closed manifold $SX$ give
\[
 \frac{\dd}{\dd s}\int_{SX}\beta_s\wedge(\dd\beta_s)^{n-1}
           =n\int_{SX}\eta\wedge(\dd\beta_s)^{n-1}=0.
\]
The last integrand is a form of degree $2n-1$ annihilating the nowhere
zero vector $W$, so it vanishes. Comparing the endpoints and using
\eqref{eq:contactvolume}, \eqref{eq:hopf} and \eqref{eq:q} yields
\begin{align}
 \deg\Psi
 &=\frac{\ell^n}{(2\pi)^n}\int_{SX}\beta\wedge(\dd\beta)^{n-1}
   =\ell^n\,\frac{(n-1)!\,V_{n-1}\Vol(X)}{L^n}\notag\\
 &=\ell^n\,2\frac{\Vol(X)}{V_n}\left(\frac{2\pi}{L}\right)^n
   =\ell^n qk^n .\label{eq:degree}
\end{align}

\emph{Counting preimages.}
Reversal acts freely on $SX$ and preserves $\Psi^{-1}(y)$ since $y$
is real. The signs at the two members of a pair agree. In fact
$R^*\alpha=-\alpha$, so the orientation sign on $SX$ is $(-1)^n$,
equal to the orientation sign of complex conjugation on
$\sphere^{2n-1}$. Differentiating the equivariance identity at a
regular preimage proves equality of the local signs. Hence $\deg\Psi$
is even. Since $\ell$ and $k$ are odd and $q\le2$, equation
\eqref{eq:degree} forces $q=2$.

Now $B=g_\pi\widehat A$ acts as the identity on the target because
$\ell$ is odd. On $SX$ it preserves $\alpha$ and hence orientation.
It commutes with $R$. Suppose $B\ne\Id$. The preimage of $y$ avoids
$\Fix(B)$ by \eqref{eq:avoid}, and $BR$ has no fixed vector by the
argument for $g_\theta\widehat A R$. The four transformations
$\Id,R,B,BR$ therefore group the preimages into quadruples, each
with equal local signs. This would imply $4\mid\deg\Psi$, whereas
\eqref{eq:degree} gives $\deg\Psi=2(\ell k)^n\equiv2\pmod4$.
The contradiction proves $B=\Id$ and hence $\widehat A=g_\pi$.
\end{proof}

The nontrivial deck transformation reverses orientation by
Lemma~\ref{lem:deck}. The second part of that lemma and
Proposition~\ref{prop:degree} now show that $X$ is a homotopy sphere.
This finishes the topological part in the middle degree.

\begin{remark}\label{rem:freeline}
When the geodesic circle acts freely, the degree argument has a
characteristic-class interpretation. Take $\ell=1$. The circle-equivariant
map $\Psi$ gives a map $SX/S^1\to\CP^{n-1}$ pulling the Hopf circle
bundle back to $SX$. Thus the degree in \eqref{eq:degree} is, up to sign,
the Euler number $\langle e^{n-1},[SX/S^1]\rangle$ by the fiber
integration used in \eqref{eq:wein}. The sign assigned to $\widehat A$
in \eqref{eq:targetaction} cancels the half-turn on any orbit preserved
by $A$. The odd weight $\ell$ achieves the same cancellation for shorter
orbits. This is why the proof does not have to establish freeness of the
circle action before determining the topology of $X$.
\end{remark}

\section{From the covering to the metric}\label{sec:finish}

We complete the proof of Theorem~\ref{thm:main}. In dimensions $n\ge4$
we have obtained a Besse metric on $M$, a smooth homotopy sphere $X$
covering $M$ in even degree $q$, and $\widetilde G^{2\pi}=\Id$.
For $2p\ne n$ these are the conclusions of Section~\ref{sec:other}
and the lifting argument applied to \eqref{eq:halfdown}. In the middle
degree they follow from \eqref{eq:coverreturn} and
Proposition~\ref{prop:degree}.

Theorem~2 of Lin and Schmidt \cite{LS} says that a Besse metric on a
smooth manifold of dimension different from three which admits a smooth
covering of even degree by a smooth homotopy sphere has constant
sectional curvature. All its hypotheses hold. The simply connected
cover $X$ is compact, so the curvature is positive by the space-form
classification. Write $X=\sphere^n(r)$ with radius $r$. The common
period $2\pi$ is an integral multiple of the prime period $2\pi r$,
so $r=1/j$ for an integer $j\ge1$. Equation~\eqref{eq:q} gives
\[
                       q=2r^n\le2.
\]
Since $q$ is positive and even, $q=2$ and $r=1$.

For $n=2,3$, Section~\ref{sec:low} gives curvature one directly.
The simply connected cover is the unit sphere, and \eqref{eq:vol}
gives the same degree two. In all dimensions $n\ge2$, the only
fixed-point-free orthogonal involution of $\sphere^n$ is the antipodal
map. Indeed, an orthogonal involution splits into its $+1$ and $-1$
eigenspaces, and any nonzero $+1$ vector would give a fixed point on
normalization. Thus $M=\sphere^n/\{\pm I\}=\mathbb{RP}^{n}$ with its quotient metric.
Together with the circle case this proves the theorem.\hfill$\square$

\subsection*{A geometric explanation of the last rigidity step}
In this problem one can also see the reduction to the classical
Blaschke theorem directly. This gives more information about the deck
transformation and explains the relevance of the half-period.
By the topological Poincar\'e theorem \cite{Smale,Freedman}, the
homotopy sphere $X$ is homeomorphic to $\sphere^n$ for $n\ge4$.
Radeschi--Wilking \cite[Theorem A]{RW} therefore gives a common prime
period $L$. For $2p\ne n$, equations \eqref{eq:halfdown} and
\eqref{eq:lift} identify the time-$\pi$ map of the lifted flow with
$\widehat A$ for some deck transformation $A$. In odd dimension
\eqref{eq:odddegree} gives $k=2\pi/L$ odd, whence
\[
   \widehat A=\widetilde G^\pi
             =\widetilde G^{kL/2}=\widetilde G^{L/2}.
\]
In even dimension with $2p\ne n$, \eqref{eq:orient} shows that $A$
reverses orientation. Hence $\widetilde G^\pi$ is a nonidentity
involution and must equal $\widetilde G^{L/2}$, the unique element
of order two in the effective geodesic circle. In the middle degree,
Proposition~\ref{prop:degree} gives the same equality. Thus in each
case $A$ is a fixed-point-free isometric involution of $X$ with
$\widehat A=\widetilde G^{L/2}$.

Let $x$ minimize $\mathrm{dist}(x,Ax)$ and let $\gamma$ be a
unit-speed minimizing segment between these points of length $d_0$.
Every smooth variation with endpoints $x_s,Ax_s$ has length at least
$d_0$. The first variation formula for arbitrary initial endpoint
velocity $w$ gives
\[
  \langle\dot\gamma(d_0),\dd A\,w\rangle
             -\langle\dot\gamma(0),w\rangle=0.
\]
Thus $\gamma$ followed by $A\gamma$ is a smooth closed geodesic
of length $2d_0$, so $2d_0\ge L$. Every geodesic starting at any
$y$ reaches $Ay$ at time $L/2$, hence every such half-arc minimizes.
No longer arc minimizes, since it can be shortened along the same
periodic geodesic. Therefore $\operatorname{inj}(X)=
\operatorname{diam}(X)=L/2$. This is the Blaschke condition.
The Berger--Kazdan rigidity theorem for Blaschke homology spheres
\cite[Appendices D and E]{Besse} now gives roundness. See also
McKay \cite[\S12]{McKay} for the volume comparison and its equality
case. The preceding volume calculation then applies. This argument
uses no assertion about the smooth classification of homotopy
four-spheres.

\end{document}